\documentclass[11pt, reqno]{amsart}
\usepackage{amssymb,amsmath,epsfig,mathrsfs, enumerate, xparse, mathtools}
\usepackage[pagewise]{lineno}

\usepackage[pagebackref,colorlinks=true,linkcolor=blue,citecolor=blue]{hyperref}

\usepackage[nodisplayskipstretch]{setspace}
\usepackage{graphicx}\usepackage[normalem]{ulem}
\usepackage{fancyhdr}
\usepackage{tikz}
\usepackage[margin=2.5cm]{geometry}

\hypersetup{
	colorlinks   = true,
	urlcolor     = blue,
	linkcolor    = blue,
	citecolor   = red ,
	bookmarksopen=true
}

\usepackage[shortlabels]{enumitem} 

\theoremstyle{plain}
\newtheorem{thrm}{Theorem}[section]

\newtheorem{rmrk}[thrm]{Remark}

\allowdisplaybreaks
\definecolor{oldink}{RGB}{0,55,165}
\definecolor{newink}{RGB}{168,18,27}
\begin{document}
	\newcommand{\sn}{\mathbb{S}^{n-1}}
	\newcommand{\SL}{\mathcal L^{1,p}( D)}
	\newcommand{\Lp}{L^p( Dega)}
	\newcommand{\CO}{C^\infty_0( \Omega)}
	\newcommand{\Rn}{\mathbb R^n}
	\newcommand{\Rm}{\mathbb R^m}
	\newcommand{\R}{\mathbb R}
	\newcommand{\Om}{\Omega}
	\newcommand{\Hn}{\mathbb H^n}
	\newcommand{\A}{\alpha }
	\newcommand{\B}{\beta}
	\newcommand{\eps}{\ve}
	\newcommand{\BVX}{BV_X(\Omega)}
	\newcommand{\p}{\partial}
	\newcommand{\IO}{\int_\Omega}
	\newcommand{\bG}{\boldsymbol{G}}
	\newcommand{\bg}{\mathfrak g}
	\newcommand{\bz}{\mathfrak z}
	\newcommand{\bv}{\mathfrak v}
	\newcommand{\Bux}{\mbox{Box}}
	\newcommand{\e}{\ve}
	\newcommand{\X}{\mathcal X}
	\newcommand{\Y}{\mathcal Y}
	\newcommand{\Z}{\mathcal Z}
	\newcommand{\la}{\lambda}
	\newcommand{\vf}{\varphi}
	\newcommand{\rhh}{|\nabla_H \rho|}
	\newcommand{\Ba}{\mathcal{B}_\beta}
	\newcommand{\Za}{Z_\beta}
	\newcommand{\ra}{\rho_\beta}
	\newcommand{\n}{\nabla}
	\newcommand{\vt}{\vartheta}
	\newcommand{\its}{\int_{\{y=0\}}}
	\newcommand{\py}{\partial_y^a}

	\numberwithin{equation}{section}

	\newcommand{\RN} {\mathbb{R}^N}
	\newcommand{\Sob}{S^{1,p}(\Omega)}
	\newcommand{\Dxk}{\frac{\partial}{\partial x_k}}
	\newcommand{\Co}{C^\infty_0(\Omega)}
	\newcommand{\Je}{J_\ve}
	\newcommand{\beq}{\begin{equation}}
		\newcommand{\bea}[1]{\begin{array}{#1} }
			\newcommand{\eeq}{ \end{equation}}
		\newcommand{\ea}{ \end{array}}
	\newcommand{\eh}{\ve h}
	\newcommand{\Dxi}{\frac{\partial}{\partial x_{i}}}
	\newcommand{\Dyi}{\frac{\partial}{\partial y_{i}}}
	\newcommand{\Dt}{\frac{\partial}{\partial t}}
	\newcommand{\aBa}{(\alpha+1)B}
	\newcommand{\GF}{\psi^{1+\frac{1}{2\alpha}}}
	\newcommand{\GS}{\psi^{\frac12}}
	\newcommand{\HFF}{\frac{\psi}{\rho}}
	\newcommand{\HSS}{\frac{\psi}{\rho}}
	\newcommand{\HFS}{\rho\psi^{\frac12-\frac{1}{2\alpha}}}
	\newcommand{\HSF}{\frac{\psi^{\frac32+\frac{1}{2\alpha}}}{\rho}}
	\newcommand{\AF}{\rho}
	\newcommand{\AR}{\rho{\psi}^{\frac{1}{2}+\frac{1}{2\alpha}}}
	\newcommand{\PF}{\alpha\frac{\psi}{|x|}}
	\newcommand{\PS}{\alpha\frac{\psi}{\rho}}
	\newcommand{\ds}{\displaystyle}
	\newcommand{\Zt}{{\mathcal Z}^{t}}
	\newcommand{\XPSI}{2\alpha\psi \begin{pmatrix} \frac{x}{\left< x \right>^2}\\ 0 \end{pmatrix} - 2\alpha\frac{{\psi}^2}{\rho^2}\begin{pmatrix} x \\ (\alpha +1)|x|^{-\alpha}y \end{pmatrix}}
	\newcommand{\ZZ}{ \begin{pmatrix} xx^{t} & (\alpha + 1)|x|^{-\alpha}x y^{t}\\
			(\alpha + 1)|x|^{-\alpha}x^{t} y &   (\alpha + 1)^2  |x|^{-2\alpha}yy^{t}\end{pmatrix}}
	\newcommand{\norm}[1]{\lVert#1 \rVert}
	\newcommand{\ve}{\varepsilon}
	\newcommand{\D}{\operatorname{div}}
	\newcommand{\G}{\mathscr{G}}
	\newcommand{\w}{\tilde{w}}
	\newcommand{\s}{\sigma}

\title[Space-like strong unique continuation]{Space-like strong unique continuation for fully nonlinear parabolic equations}
	
\author{Agnid Banerjee}
\address{School of Mathematical and Statistical Sciences\\ Arizona State University \\ Tempe, AZ 85287-1804\\USA}\email[Agnid Banerjee]{agnid.banerjee@asu.edu}

\author{Nicola Garofalo}
\address{School of Mathematical and Statistical Sciences\\ Arizona State University \\ Tempe, AZ 85287-1804\\USA}\email[Nicola Garofalo]{nicola.garofalo@asu.edu }

\begin{abstract}
We establish space-like strong unique continuation for viscosity solutions of
\[
u_t = F(D^2u,Du,u),
\]
where $F$ is uniformly elliptic and globally Lipschitz, is $C^{1,1}$ near $(M,p,z)=(0,0,0)$, and satisfies $F(0,0,0)=0$. If $u(\cdot,0)$ vanishes to infinite order at one point, then $u(\cdot,0)$ vanishes throughout the connected spatial domain. We do not assume  convexity or concavity of $F$. The proof combines time regularity, elliptic boundary expansions on the final time slice, small-perturbation regularity, and linear parabolic unique continuation. 
A quadratic blow-up at the point of tangency allows us to use only
the assumed $C^{1,1}$ regularity of $F$ in a neighborhood of
$(M,p,z)=(0,0,0)$.
\end{abstract}

\maketitle

\section{Introduction and statement of the main result}\label{intro}

We consider the following  fully nonlinear parabolic equation
\begin{equation}\label{eq:main}
u_t = F(D^2 u, Du, u ), 
\end{equation}
under the following assumptions:   
\begin{itemize}
\item[(A)] $F(0, 0, 0)= 0$. 
\item[(B)] $F$ is  uniformly elliptic and Lipschitz; i.e., 
there exist constants $0<\lambda\leq\Lambda$ and $\gamma,\eta\geq0$  such that  for every $M, N \in S_n$ (the space of $n\times n$ symmetric matrices) such that $N\geq 0$, $p, q \in \Rn$ and $z, w \in \R$
\begin{equation}\label{assumptn}
\lambda||N||  - \gamma |p-q| - \eta |z- w| \leq F(M+N, p , z) - F(M, q , w) \leq \Lambda ||N|| + \gamma |p-q| + \eta |z-w|,
\end{equation}
where $\|\cdot\|$ denotes the Hilbert-Schmidt norm of the matrix. 
\item[(C)] $F$ is $C^{1,1}$ in  its arguments  $(M, p, z)$ in a  neighborhood of   $(0,0,0)$.
\end{itemize}

A continuous function $u $ defined in a neighborhood $V$ of $(x_{0}, t_{0})$ is said to vanish of infinite order backward at $(x_0, t_0)$  if for each $k\geq 0$ there exists $C_k\ge 0$ such that
\begin{equation}\label{vanishing1}
|u(x,t)|  \leq C_{k}(|x-x_0|^2 + |t-t_0|)^{k},\ \ \ \text{for every}\ (x, t) \in V\  \text{with}\  t \leq t_0.   
\end{equation}

We are interested in whether a viscosity solution $u$ of \eqref{eq:main} whose time slice vanishes to infinite order at $x_0$ must vanish in a space-like neighborhood of $x_0$. That is, does there exist $r_0>0$ such that $u(x,t_0)=0$ for every $x\in B_{r_0}(x_0)$? This is a space-like strong unique continuation property. It is distinct from continuation backward in time, which fails even for the standard heat equation; for an unusual fundamental solution of the latter supported in a time strip, see Jones \cite{J}.

We say that $u(\cdot,t_0)$ vanishes to infinite order in space at $x_0$ if, for every $k>0$,
\begin{equation}\label{vanishing}
 |u(x,t_0)|=O(|x-x_0|^k)\qquad (x\to x_0).
\end{equation}
Condition \eqref{vanishing1} implies \eqref{vanishing} by taking $t=t_0$. In Theorem \ref{main} we assume only this spatial estimate at one point and prove that $u(\cdot,t_0)$ vanishes throughout the connected spatial domain.

The elliptic counterpart of \eqref{eq:main} was studied by Armstrong and Silvestre in \cite{AS}, where, for the first time, a strong unique continuation result was established for fully nonlinear elliptic equations under analogous structural assumptions. 

A fundamental difficulty in proving unique continuation for fully nonlinear elliptic, as well as parabolic, equations is that the general a priori theory gives only $C^{1,\alpha}$ regularity
for solutions of fully nonlinear equations, even when $F$ is smooth;
see \cite{NV} for elliptic examples where higher regularity fails. Such degree of regularity does not provide a
linearized equation with Lipschitz principal coefficients, as required
by the classical strong unique continuation results. At a point of infinite-order vanishing,
however, rescaling makes the solution sufficiently small for Savin's
theorem \cite{S} to give the regularity needed for linearization.
Armstrong and Silvestre combine this result with boundary Harnack
to continue the argument across the boundary of the zero set.

These two ingredients ultimately allow one to reduce the problem to the classical strong unique continuation theory for linear divergence-form equations of the type
\begin{equation}\label{lineare}
\text{div}(A(x)Du) + \langle b(x),Du\rangle + c(x)u= 0,
\end{equation}
where $A$ is a Lipschitz continuous matrix-valued function with real coefficients. For \eqref{lineare}, the strong unique continuation property follows either from the Carleman estimates in \cite{AKS}, or from the almost  monotonicity of the frequency approach of Garofalo and Lin, see \cite{GL1, GL2}.

Let us now turn to the parabolic counterpart of \eqref{lineare}:
\begin{equation}\label{lp}
u_t = \operatorname{div}(A(x,t)Du)
+\langle b(x,t),Du\rangle
+c(x,t)u.
\end{equation}
For such equations, space-like strong unique continuation under the
assumptions that $A$ is Lipschitz continuous in $x$ and
$1/2$-H\"older continuous in $t$ was established by Escauriaza,
Fern\'andez, and Vessella in \cite{EF,EFV}, using Carleman estimates. Their result is recorded in Theorem \ref{linearp} below.

In \cite{B} the first named author established a local space-like vanishing conclusion under infinite-order vanishing in space-time. The argument in the present  paper has two additional features: it obtains the initial zero neighborhood from infinite-order vanishing of the time slice alone, and it propagates that zero neighborhood throughout the connected spatial domain. The latter step uses elliptic boundary expansions at an interior tangent ball of the slice zero set.

Our main result is the following.

\begin{thrm}\label{main}
Let $u$ be a viscosity solution of the uniformly parabolic equation
\eqref{eq:main} in $B_1\times(-1,0]$, where $F$ satisfies assumptions
\emph{(A)-(C)}. If $u$ vanishes to infinite order in space at $(0,0)$
in the sense of \eqref{vanishing}, then
\[
u(x,0)=0\qquad\text{for every }x\in B_1.
\]
\end{thrm}

The proof of Theorem \ref{main} proceeds as follows. We first show that space-like
infinite-order vanishing at $(0,0)$ implies $u_t(0,0)=0$. The key
observation is that the regularity of $u_t$ turns the equation on the
time slice $t=0$ into an elliptic equation with a H\"older continuous
right-hand side. A quadratic barrier argument then gives
$u_t(0,0)=0$. Together with the H\"older regularity of $u_t$, this
yields parabolic flatness of order $2+\alpha$. After rescaling, we
apply the small-perturbation theorem of \cite{YW} to obtain the
regularity needed to linearize the equation. The linear space-like
unique continuation theorem, Theorem \ref{linearp}, then shows that
$u(\cdot,0)$ vanishes on a nonempty open subset of $B_1$.

The main remaining challenge is to continue this zero set across its
boundary. At a boundary point admitting an interior tangent ball, we
again use the regularity of $u_t$ to obtain an elliptic equation on
the time slice. The boundary expansion of Silvestre--Sirakov
\cite{SS} gives superquadratic spatial flatness there. Combined with
the H\"older regularity of $u_t$, this yields parabolic flatness, so
the flatness result of \cite{YW} again gives the regularity needed to
linearize. Applying Theorem \ref{linearp} then propagates the zero set
across its boundary and completes the proof of Theorem \ref{main}.

\section{Notations and preliminaries}\label{s:n}
In this section we introduce the relevant notation and collect some results that will be used in the proof of our main results.
Points in $\Rn$ will be denoted by $x, y$, etc. Whenever convenient, the partial derivative $\partial_{x_i} f$  will be denoted by $f_i$ or $D_i f$, that in $t$ will be denoted by $f_t$ or by $\p_t f$. We will often write $D f$ and  $\operatorname{div} f$ instead of  $\nabla_x f$ and $ \operatorname{div}_x f$, respectively.  Given an open set $\Om\subset \Rn\times \R$,
we indicate with $C_0^{\infty}(\Omega)$ the set of functions in $C^\infty(\Om)$ having compact support in $\Omega$.  We will denote by $B_r(x)$ the ball of radius $r$ centred at $x \in \R^n$, whereas we let $Q_r(x,t) = B_r(x) \times (t-r^2,t]$ denote the space-time backward cylinder. When $x = 0$ and $t=0$ we will simply write $B_r$ and $Q_r$, instead of $B_r(0)$ and $Q_r(0,0)$, respectively. 

Since we use this result crucially in our proof of Theorem \ref{main}, we state the
precise version we need. We refer to \cite[Theorem 2]{EFV} and Remark
\ref{imp} below. Although that theorem is formulated for backward
parabolic operators, it applies in our setting after the change of
time variable $t=-s$. The conclusion throughout $B_1$ follows by applying the local estimate in overlapping interior cylinders.

\begin{thrm}\label{linearp}
Let $u$ be a solution of the uniformly parabolic equation \eqref{lp}
in $B_1(0)\times(-1,0]$. Assume that $b$ and $c$ are bounded and that
\[
|A(x,t)-A(y,s)|
\leq M\bigl(|x-y|^2+|t-s|\bigr)^{1/2}.
\]
If $u$ vanishes to infinite order in space at $(0,0)$, in the sense
that
\[
|u(x,0)|=O(|x|^k)\qquad\text{as }|x|\to0
\]
for every $k>0$, then $u(x,0)=0$ throughout $B_1(0)$.
\end{thrm}

\begin{rmrk}\label{imp}
The result in \cite{EF} is stated under the assumption of infinite-order
vanishing in both space and time, as in \eqref{vanishing1}. However,
space-like infinite-order vanishing alone suffices. This follows from
the conditional space-like doubling result in \cite[Theorem 2]{EFV}.
Alternatively, Alessandrini and Vessella \cite{AV} show that, for
solutions of \eqref{lp}, infinite-order vanishing in space-time is
equivalent to space-like infinite-order vanishing.
\end{rmrk}

We refer to \cite[Chapter 4]{L} for the precise definitions of the
parabolic Schauder spaces $H^\alpha$ and, more generally,
$H^{k,\alpha}$. We first state the regularity result for fully
nonlinear parabolic equations that will be used below.

\begin{thrm}\label{reg}
Let $u$ be a viscosity solution of \eqref{eq:main} in $Q_1$, and suppose
that $F$ satisfies assumptions \emph{(A)-(C)}. Then there exists
$\alpha>0$ such that
\[
u\in H^{1, \alpha}_{\mathrm{loc}}(Q_1)
\qquad\text{and}\qquad
u_t\in H^\alpha_{\mathrm{loc}}(Q_1).
\]
\end{thrm}

\noindent Theorem~\cite[Theorem 1.1]{CK} is stated for an operator without dependence in the argument $u$. To apply it to \eqref{eq:main}, introduce an additional spatial variable $y$ and set $U(x,y,t)=e^yu(x,t)$. For $M\in\mathcal S_{n+1}$ and $P=(P_x,P_y)\in\mathbb R^{n+1}$ define
\[
G(M,P,y)=e^yF(e^{-y}M_{xx},e^{-y}P_x,e^{-y}P_y)+M_{yy}-P_y.
\]
Then $U_t=G(D^2U,DU,y)$ in the viscosity sense. Indeed, at an upper contact of a test function $\psi$ with $U$, differentiation in the $y$-variable gives $\psi_y=U$ and $\psi_{yy}\geq U$. The restriction of $e^{-y}\psi$ to that $y$-slice tests the equation for $u$, and the two inequalities give the required upper-test inequality for $G$. At a lower contact the inequalities reverse.

The added term $M_{yy}$ makes $G$ uniformly elliptic in the new variable. The bounds in \eqref{assumptn}, applied successively to the rank-one summands of a nonnegative matrix, give uniform ellipticity in the remaining variables. They also give the required Lipschitz bound in $P$. Since $F(0,0,0)=0$ and $F$ is globally Lipschitz, $G(0,0,y)=0$ and, for $y,y'$ in a fixed bounded interval,
\[
|G(M,P,y)-G(M,P,y')|
 \leq C|y-y'|(\|M\|+|P|).
\]
Thus the spatial dependence of $G$ meets the hypothesis of \cite[Theorem 1.1]{CK}. Applying that theorem on backward cylinders whose upper times increase to zero gives a locally uniform H\"older extension of $U_t$ to $t=0$. At $y=0$ this is the left time derivative of $u$, as follows by integrating $u_t$ from $-h$ to $0$ and letting $h\downarrow0$. The assertion about the spatial gradient follows from the standard interior $C^{1,\alpha}$ estimates for uniformly parabolic equations; see \cite{W1,W2}.

We next recall the flatness result of Yu Wang that will be used in our
analysis.

\begin{thrm}[{\cite[Theorem 1.1]{YW}}]\label{used}
Suppose that $F$ satisfies assumptions \emph{(A)-(C)}. There exists a
constant $c>0$ such that, if $u$ is a viscosity solution of
\eqref{eq:main} and
\[
\sup_{Q_1}|u|\leq c,
\]
then $u\in H^{2,\alpha}(Q_{1/2})$.
\end{thrm}

\begin{rmrk}
By decreasing $\alpha>0$ if necessary, we may assume that the same
exponent $\alpha$ is used in Theorems \ref{reg} and \ref{used}.
\end{rmrk}

\section{Proof of the main result}

In this section we provide the

\begin{proof}[Proof of Theorem \ref{main}]
Define
\begin{equation}\label{defv}
v(x)\overset{\mathrm{def}}{=}u(x,0),
\qquad
f(x)\overset{\mathrm{def}}{=}u_t(x,0).
\end{equation}
By Theorem \ref{reg}, $u_t$ exists classically and is H\"older
continuous. We first claim that $v$ solves
\begin{equation}\label{eeq}
F(D^2v,Dv,v)=f
\end{equation}
in $B_1$ in the viscosity sense.

This fact is standard in the theory of viscosity solutions, but we
include a proof for completeness. We prove the subsolution property;
the supersolution property follows by an analogous argument. The proof
adapts an idea from \cite{CKS}.

Let $\phi\in C^2$ be such that $v-\phi$ has a strict local maximum at
$x_0\in B_1$. Set $f_0=u_t(x_0,0)$. For each $k>0$, define
\[
\phi_k(x,t)=\phi(x)+f_0t+kt^2.
\]
Let $(x_k,t_k)$ be a maximum point of $u-\phi_k$ in a sufficiently
small closed backward parabolic neighborhood of $(x_0,0)$. We claim
that $(x_k,t_k)\to(x_0,0)$ as $k\to\infty$.

First, $t_k\to0$. Otherwise, along a subsequence, $|t_k|$ would be
bounded below by a positive constant, and the term $-kt_k^2$ would
force $u(x_k,t_k)-\phi_k(x_k,t_k)\to-\infty$, contradicting the
maximality of $(x_k,t_k)$. Now suppose that $(x_k,t_k)$ does not
converge to $(x_0,0)$. Passing to a subsequence, we may assume that
$(x_k,t_k)\to(y_0,0)$ for some $y_0\ne x_0$. By maximality,
\[
\begin{aligned}
u(x_k,t_k)-\phi(x_k)-f_0t_k
&\geq u(x_k,t_k)-\phi_k(x_k,t_k)\\
&\geq u(x_0,0)-\phi_k(x_0,0)\\
&=u(x_0,0)-\phi(x_0).
\end{aligned}
\]
Taking the limit gives
\[
v(y_0)-\phi(y_0)\geq v(x_0)-\phi(x_0),
\]
contradicting the strict local maximality of $v-\phi$ at $x_0$.
Therefore, $(x_k,t_k)\to(x_0,0)$.

The viscosity subsolution inequality for $u$ at $(x_k,t_k)$ gives
\[
F\bigl(D^2\phi(x_k),D\phi(x_k),u(x_k,t_k)\bigr)
\geq f_0+2kt_k.
\]
This inequality also applies when $t_k=0$, since $(x_k,0)$ is interior
with respect to backward parabolic neighborhoods. If $t_k=0$, then
$2kt_k=0$. If $t_k<0$, the maximum is interior in time, and the
classical differentiability of $u$ in time gives
\begin{equation}\label{conv1}
u_t(x_k,t_k)=\partial_t\phi_k(x_k,t_k)=f_0+2kt_k.
\end{equation}
Thus, in either case, $2kt_k\to0$ as $k\to\infty$. For $t_k<0$, this
follows from \eqref{conv1},  the continuity of $u_t$ and the convergence
$(x_k,t_k)\to(x_0,0)$. Passing to the limit in the viscosity
inequality, we obtain
\[
F\bigl(D^2\phi(x_0),D\phi(x_0),v(x_0)\bigr)
\geq u_t(x_0,0)=f(x_0).
\]
Hence $v$ is a viscosity subsolution of \eqref{eeq}. The supersolution
property is proved similarly. Therefore, $v$ solves \eqref{eeq}, with
$f\in C^\alpha$.

By the space-like infinite-order vanishing hypothesis, $v$ vanishes to
infinite order at $0$. We claim that this implies
\begin{equation}\label{vaf}
f(0)=0.
\end{equation}
Indeed, for every $\ve>0$, infinite-order vanishing gives
$|v(x)|\leq\ve|x|^2$ in a sufficiently small ball. Thus
$\ve|x|^2$ touches $v$ from above at $0$, while
$-\ve|x|^2$ touches it from below. The viscosity inequalities
give
\begin{equation*}
F(2\ve I,0,0)\geq f(0)\geq F(-2\ve I,0,0).
\end{equation*}
Letting $\varepsilon\to0$ and using the continuity of $F$, we obtain
$f(0)=F(0,0,0)$. Since $F(0,0,0)=0$, this proves \eqref{vaf}.

In particular, $u_t(0,0)=f(0)=0$. By Theorem \ref{reg}, for all
sufficiently small $r>0$,
\begin{equation}\label{eq05}
|u_t(x,t)|
=|u_t(x,t)-u_t(0,0)|
\leq Cr^\alpha
\qquad\text{for }(x,t)\in Q_r(0,0).
\end{equation}
By the fundamental theorem of calculus in time,
\[
u(x,t)=u(x,0)+\int_0^t u_t(x,s)\,ds.
\]
After decreasing $\alpha$ if necessary, assume $0<\alpha<1$. Since
$v$ vanishes to infinite order, $|v(x)|\leq C|x|^3$ near $0$.
Therefore, for $|x|\leq r$ and $-r^2\leq t\leq0$, estimates
\eqref{eq05} and $v(x)=u(x,0)$ give
\begin{align}
|u(x,t)|
&\leq Cr^3+C|t|r^\alpha \notag\\
&\leq Cr^{2+\alpha}.
\label{flat1}
\end{align}

For $r>0$, define the parabolic rescaling
\begin{equation}\label{resc}
u_r(x,t)=\frac{u(rx,r^2t)}{r^2}.
\end{equation}
Then $u_r$ solves, in the viscosity sense in $Q_1$,
\[
F(D^2u_r,rDu_r,r^2u_r)=(u_r)_t.
\]
Equivalently, with
\[
\widetilde F(M,p,z)\overset{\mathrm{def}}{=}F(M,rp,r^2z),
\]
the rescaled equation is
\[
\widetilde F(D^2u_r,Du_r,u_r)=(u_r)_t.
\]
For $r<1$, $\widetilde F$ satisfies the same structural assumptions
A), B), and C), with structural constants that do not worsen as
$r\to0$. Estimate \eqref{flat1} yields
\[
\|u_r\|_{L^\infty(Q_1)}\leq Cr^\alpha\longrightarrow0
\qquad\text{as }r\to0.
\]
Thus, for sufficiently small $r$, $u_r$ satisfies the hypotheses of
the flatness result, Theorem \ref{used}. Scaling back, we obtain
\[
u\in H^{2,\alpha}(Q_{r/2}).
\]

 After shrinking the cylinder, $(D^2u,Du,u)$ lies in a convex neighborhood of the origin on which $F$ is $C^{1,1}$. To see this, observe that the spatial infinite-order vanishing of $v$ and the $H^{2,\alpha}$ regularity just obtained give
\[
v(0)=0,\qquad Dv(0)=0,\qquad D^2v(0)=0.
\]
For a coordinate vector $e$ and small $h\ne0$, let $w_h=(u(x+he,t)-u(x,t))/h$. Subtracting the equations at $x+he$ and $x$ shows that $w_h$ solves a linear uniformly parabolic equation whose coefficients are averages of $DF$ along the segment joining the corresponding values of $(D^2u,Du,u)$. Their $H^\alpha$ bounds and ellipticity constants are independent of $h$. Interior Schauder estimates \cite{L} give a uniform $H^{2,\alpha}$ bound for $w_h$ on a smaller cylinder. Passing to the limit, we obtain $D_eu\in H^{2,\alpha}$ there, and therefore $u\in H^{3,\alpha}$ on a still smaller cylinder $Q_{r_0}$.

In particular, $D^2u$ is Lipschitz in space. It is also $1/2$-H\"older continuous in time: for $w=D_eu$, comparison of $D_iw$ with its spatial difference quotient of step $d=|t-s|^{1/2}$ gives
\[
|D_iw(x,t)-D_iw(x,s)|
 \leq C\left(d+\frac{|t-s|}{d}\right)
 \leq C|t-s|^{1/2}.
\]

Since $u$ is now a classical solution of \eqref{eq:main}, we can linearize
\eqref{eq:main} in $Q_{r_0}$:
\begin{equation}\label{lz}
a_{ij}(x,t)u_{ij}+b_i(x,t)u_i+c(x,t)u=u_t,
\end{equation}
where
\[
\begin{aligned}
a_{ij}(x,t)
&=\int_0^1
F_{M_{ij}}\bigl(sD^2u(x,t),sDu(x,t),su(x,t)\bigr)\,ds,\\
b_i(x,t)
&=\int_0^1
F_{p_i}\bigl(sD^2u(x,t),sDu(x,t),su(x,t)\bigr)\,ds,\\
c(x,t)
&=\int_0^1
F_z\bigl(sD^2u(x,t),sDu(x,t),su(x,t)\bigr)\,ds.
\end{aligned}
\]
We represent the derivative in the symmetric matrix variable by $D_MF:N=\operatorname{tr}(D_MF\,N)$. The averaged matrix has the ellipticity bounds of \eqref{assumptn}. In divergence form the drift is $b_j-\sum_i\partial_i a_{ij}$, with weak spatial derivatives in $L^\infty$.
The $H^{3,\alpha}$ regularity of $u$, together with the $C^{1,1}$
regularity of $F$, ensures that the coefficients $a_{ij}$ are
Lipschitz continuous in $x$ and $1/2$-H\"older continuous in $t$.
Writing the principal part in divergence form and absorbing the
derivatives of $a_{ij}$ into the bounded drift, we see that the
coefficients satisfy the hypotheses of Theorem \ref{linearp}
throughout $Q_{r_0}$. Applying that theorem at $(0,0)$ and using the
space-like infinite-order vanishing of $u$ there, we obtain
\begin{equation}\label{vp1}
u(\cdot,0)=v(\cdot)\equiv0\quad\text{in }B_{r_0}.
\end{equation}

Following \cite{AS}, suppose, for contradiction, that $v$ is not
identically zero in $B_1$. Since $v$ vanishes in $B_{r_0}$, the
interior of $\{v=0\}$ is nonempty. Let $W$ be a connected component
of this interior. Then $W\ne B_1$. In $W$, equation \eqref{eeq} gives
\begin{equation}\label{f0}
f=F(0,0,0)=0.
\end{equation}
Consequently, if $x_0\in\partial W\cap B_1$, continuity of $f$ gives
$f(x_0)=0$. Since $f\in C^\alpha$, it follows that
\begin{equation}\label{fdec}
|f(x)|\leq C|x-x_0|^\alpha
\end{equation}
near $x_0$.

Choose $z\in\partial W\cap B_1$, which exists since $B_1$ is connected and $W$ is nonempty and proper. Choose $x_c\in W$ so close to $z$ that $R=\operatorname{dist}(x_c,\mathbb R^n\setminus W)<\operatorname{dist}(x_c,\partial B_1)$. A nearest point $x_0$ of the closed complement belongs to $\partial W\cap B_1$, and $B=B_R(x_c)\subset W$ is tangent there.

Since translations and rotations preserve the
structural assumptions on the operator, we may assume, after a change
of coordinates, that $x_0=0$ and that the tangent plane to
$\Gamma=\partial B$ at $0$ is $\{x_n=0\}$. For sufficiently small
$\rho>0$, consider the exterior region
\[
\Omega_+=B_\rho(0)\setminus\overline{B}.
\]
There, $v$ solves the boundary value problem
\begin{equation}\label{D}
\begin{cases}
F(D^2v,Dv,v)=f(x) & \text{in }\Omega_+,\\
v=0 & \text{on }\Gamma\cap B_\rho.
\end{cases}
\end{equation}

\begin{figure}[ht]
\centering
\begin{tikzpicture}[scale=0.7,>=stealth]
  \def\BallRad{3.2}
  \def\OuterRad{2.1}

  \fill[blue!15] (0,-\BallRad) circle (\BallRad);
  \fill[gray!35] (0,0) circle (\OuterRad);
  \begin{scope}
    \clip (0,0) circle (\OuterRad);
    \fill[blue!15] (0,-\BallRad) circle (\BallRad);
  \end{scope}

  \draw[blue!60!black,thick] (0,-\BallRad) circle (\BallRad);
  \draw[black,thick] (0,0) circle (\OuterRad);

  \draw[dashed,gray] (-2.25,0)--(2.25,0)
    node[right] {$\{x_n=0\}$};
  \draw[->] (0,-6.7)--(0,2.8) node[above] {$x_n$};

  \fill (0,0) circle (2pt) node[above right] {$x_0=0$};
  \fill (0,-\BallRad) circle (2pt) node[below right] {$x_c$};
  \node at (-1.55,-1.15) {$B\subset W$};
  \node at (0.55,0.95) {$\Omega_+$};
  \node at (1.45,1.5) {$B_\rho$};
  \draw[->] (1.15,-0.55)--(0.85,-0.13)
    node[below right] {$\Gamma=\partial B$};
\end{tikzpicture}
\caption{A schematic cross-section near the tangency point. The gray
region is $\Omega_+=B_\rho(0)\setminus\overline{B}$.}
\label{fig:tangent-ball}\label{ht}
\end{figure}
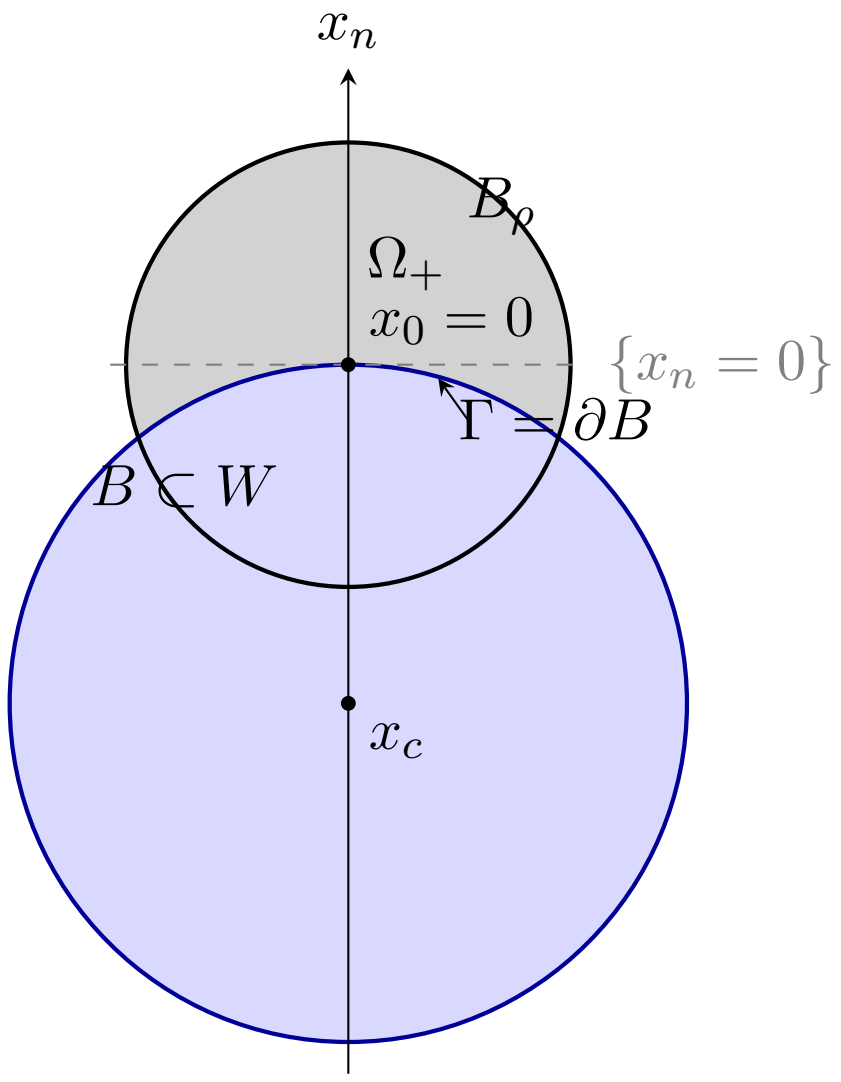

At this point, our adaptation of the boundary Harnack argument
diverges somewhat from that of \cite{AS}. It is based on the
implementation in \cite{B1}, where the result of \cite{AS} was
extended to fully nonlinear equations with $x$-dependent operators.

To apply \cite[Theorem 1.2]{SS}, set
\[
G(M,p,x)=F(M,p,v(x))-F(0,0,v(x)),\qquad
 g(x)=f(x)-F(0,0,v(x)).
\]
By Theorem~\ref{reg}, $v$ is locally Lipschitz. Hence $G(0,0,x)=0$ and $g$ is locally H\"older continuous. We verify the required dependence of $G$ on $x$. Put $s=\|M\|+|p|$. Choose $\delta>0$ so that $F$ is $C^{1,1}$ when $s\leq\delta$ and $|z|\leq\delta$, and shrink the neighborhood of the contact point so that $|v|<\delta$ there. If $s\leq\delta$, the fundamental theorem of calculus in the last variable and the Lipschitz continuity of $F_z$ give
\[
\begin{aligned}
|G(M,p,x)-G(M,p,y)|
&=\left|\int_{v(y)}^{v(x)}
  \bigl(F_z(M,p,z)-F_z(0,0,z)\bigr)\,dz\right|\\
&\leq Cs|v(x)-v(y)|.
\end{aligned}
\]
If $s>\delta$, the global Lipschitz bound in the last variable gives
\[
|G(M,p,x)-G(M,p,y)|
 \leq 2\eta|v(x)-v(y)|
 \leq \frac{2\eta}{\delta}s|v(x)-v(y)|.
\]
Thus
\[
|G(M,p,x)-G(M,p,y)|
 \leq C|x-y|(\|M\|+|p|),
\]
which implies the spatial H\"older condition in \cite{SS} after decreasing the exponent if necessary. The ellipticity and gradient bounds follow from \eqref{assumptn}. We apply the theorem near the contact point, where the boundary is a smooth portion of the sphere and $v=0$ on it.

Applying the boundary expansion theorem of Silvestre--Sirakov,
\cite[Theorem 1.2]{SS}, to \eqref{D}, we obtain, for $x\in\Omega_+$
near $0$,
\begin{equation}\label{btay}
v(x)=v(0)+\langle Dv(0),x\rangle
+\frac12\langle Ax,x\rangle+O(|x|^{2+\alpha}),
\end{equation}
where $A$ is the boundary Hessian provided by that theorem. If
necessary, we decrease $\alpha>0$ so that it is compatible with the
regularity of the data. The boundary equation in Theorem 1.2 of
\cite{SS} gives
\begin{equation}\label{beq}
F(A,Dv(0),v(0))=f(0).
\end{equation}

We next show that
\begin{equation}\label{A}
A=0.
\end{equation}
The function $v$ solves the uniformly elliptic equation \eqref{eeq}
with H\"older continuous right-hand side. Interior $C^{1,\beta}$
regularity therefore gives $v\in C^{1,\beta}$ in a neighborhood of
$0$. Since $v\equiv0$ in $B$, we have
\begin{equation}\label{dv}
v(0)=0,\qquad Dv(0)=0.
\end{equation}
Moreover, $Dv=0$ on $\Gamma$ near $0$, by continuity from $B$.

Write $P(y)=\frac{1}{2} \langle A y, y\rangle$ and orient $e_n$ toward the exterior of $B$. Since $v=Dv=0$ at the contact point, \eqref{btay} gives $v(x)=P(x)+O(|x|^{2+\alpha})$ on the exterior, also on its closure by continuity. The spherical boundary has local graph $x_n=h(x')$ with $h(0)=Dh(0)=0$. Substituting $(ry',h(ry'))$, dividing by $r^2$ and letting $r\downarrow0$ gives $P(y',0)=0$ for every $y'$.

On fixed compact sets put $v_r(y)=r^{-2}v(ry)$. These functions converge locally uniformly to $V=P$ on $y_n\ge0$ and $V=0$ on $y_n<0$. Indeed, on the exterior the rescaled remainder is bounded by $Cr^\alpha|y|^{2+\alpha}$, and on the interior $v_r=0$. Where the rescaled sphere and its tangent plane assign opposite sides, $|y_n|\le C_Kr$ on a compact set $K$, and $P$ tends uniformly to zero there because $P(y',0)=0$.

The slice equation holds on both sides and across the sphere. Hence on each fixed ball $v_r$ solves
\[
 F(D^2v_r,rDv_r,r^2v_r)=f(ry).
\]
The operators converge locally uniformly on bounded arguments to $F(M,0,0)$ and $f(ry)\to f(0)=0$. Viscosity stability gives $F(D^2V,0,0)=0$ on the whole ball, including the plane. Interior $C^{1,\theta}$ regularity for this constant-coefficient uniformly elliptic equation \cite{CC} implies that $DV$ is continuous across the plane. Its lower trace is zero and its upper trace is $A(y',0)$. Therefore $A$ annihilates every tangential vector, and symmetry implies $A=a e_n\otimes e_n$ for some real $a$.

Since $f(0)=0$, equations \eqref{beq} and \eqref{dv} imply
\[
F(ae_n\otimes e_n,0,0)=0=F(0,0,0).
\]
Uniform ellipticity implies that the map
\[
a\longmapsto F(ae_n\otimes e_n,0,0)
\]
is strictly increasing. Hence $a=0$, proving \eqref{A}.

Combining \eqref{btay}, \eqref{dv}, and \eqref{A}, we obtain the
spatial decay
\begin{equation}\label{eq4}
|u(x,0)|=|v(x)|\leq C|x|^{2+\alpha}
\end{equation}
near the tangent point $0\in\partial W$.

We again use the time regularity. Since $u_t(0,0)=f(0)=0$, Theorem
\ref{reg} implies that, for all sufficiently small $r>0$,
\begin{equation}\label{eq5}
|u_t(x,t)|=|u_t(x,t)-u_t(0,0)|\leq Cr^\alpha
\qquad\text{for }(x,t)\in Q_r(0,0).
\end{equation}
By the fundamental theorem of calculus in time,
\[
u(x,t)=u(x,0)+\int_0^t u_t(x,s)\,ds.
\]
Therefore, for $|x|\leq r$ and $-r^2\leq t\leq0$, estimates
\eqref{eq4} and \eqref{eq5} give
\begin{align}
|u(x,t)|
&\leq Cr^{2+\alpha}+C|t|r^\alpha \notag\\
&\leq Cr^{2+\alpha}.
\label{flat}
\end{align}

This estimate is analogous to \eqref{flat1}. Repeating the rescaling,
flatness, and regularity arguments in \eqref{resc}--\eqref{vp1}, we
obtain a radius $r_1>0$ such that $u$ satisfies a linear equation of
the form \eqref{lz} in $Q_{r_1}$, with coefficients satisfying the
hypotheses of Theorem \ref{linearp} there.

Choose $\widetilde x\in B\cap B_{r_1/8}(0)$. Since $B$ is open, $v$ is identically zero in a neighborhood of $\widetilde x$. The backward cylinder of radius $r_1/2$ centered at $(\widetilde x,0)$ is contained in $Q_{r_1}(0,0)$. Translation and parabolic dilation therefore permit application of Theorem~\ref{linearp} with center $\widetilde x$. It follows that $v=0$ on $B_{r_1/2}(\widetilde x)$, which contains $0$ in its interior. This ball meets $W$, so their union is a connected open subset of $\{v=0\}$ containing $W$ and $0$. Maximality of the component $W$ gives $0\in W$, contradicting $0\in\partial W$.

\end{proof}

\medskip

 \textbf{Declaration on the use of AI tools:} ChatGPT assisted with the presentation, with Figure~\ref{ht}, and with checking details of the exposition. 
All mathematical ideas, results, and arguments were developed exclusively by the authors.

\end{document}